\documentclass[12pt]{article}
\usepackage[english]{babel}
\usepackage{amssymb,amsmath,graphics}

\newcommand{\R}{ \mathbb R }
\newcommand{\Q}{ \mathbb Q }
\newcommand{\Z}{ \mathbb Z }
\newcommand{\N}{ \mathbb N }
\newcommand{\C}{ \mathbb{C}}
\newcommand{\F}{ \mathbb F }

\def\<{\langle}
\def\>{\rangle}

\newfont\recht{cmr12}

\def\cP{{\cal P}}

\def\cO{{\cal O}}
\def\cM{{\cal M}}

\def\N{{\Bbb N}}
\def\Z{{\Bbb Z}}

\def\C{{\Bbb C}}
\def\Q{{\Bbb Q}}
\def\R{{\Bbb R}}

\def\F{{\Bbb F}}

\def\qed{{\hfill\hphantom{.}\nobreak\hfill$\Box$}}
\def\proof{{\bf PROOF. }}
\newtheorem{lemma}{Lemma}[section]
\newtheorem{cor}[lemma]{Corollary}
\newtheorem{fact}[lemma]{Fact}
\newtheorem{remark}[lemma]{Remark}
\newtheorem{theo}[lemma]{Theorem}

\newtheorem{example}[lemma]{Example}
\newtheorem{question}[lemma]{Question}

\def\qed{{\hfill\hphantom{.}\nobreak\hfill$\Box$}}
\def\proof{{\bf Proof. }}

\parskip\medskipamount

\begin{document}
\title{\bf Non-elementary generation of $SL_2(R[1/\pi])$ and of $SL_2(F[t_1, t_1^{-1}, t_2, t_2^{-1}])$}
\author{\Large Peter Abramenko}
\date{{\footnotesize University of Virginia, Charlottesville, USA, {\tt pa8e@virginia.edu}}}
\maketitle

\begin{abstract}
For a noetherian domain $R$ with a prime element $\pi \in R$, we show, using the action of
$SL_2(R[1/\pi])$ on a suitable Bruhat-Tits tree, that 
$SL_2(R[1/\pi])\neq E_2(R[1/\pi])$ if $R/\pi R$ is not a PID. We also explicitly exhibit
many elements in $SL_2(R[1/\pi]) \setminus E_2(R[1/\pi])$ in this case. These results are then applied 
in order to show that $SL_2(F[t_1, t_1^{-1}, t_2, t_2^{-1}])$ is not generated by
elementary matrices for all fields $F$ which are not algebraic extensions of finite
fields. This settles most of the remaining part of the old question which Laurent polynomial 
rings over fields are $GE_2$-rings in the sense of P.M. Cohn.
\end{abstract}

{\footnotesize {\bf Mathematics Subject Classification 2020:}
20E08, 20E06, 20H25; 13F20; 12E.  }

\section{Introduction}
In his seminal paper \cite{Co}, P.M. Cohn introduced the notion
of a $GE_n$-ring, where $n$ is a natural number. A commutative ring $R$ with 1 is a $GE_n$-ring if
and only if $SL_n(R)$ is generated by elementary matrices. The latter are defined in the usual way; 
for $n=2$ we recall this definition in Section~\ref{notGE-2}. If we denote by $E_n(R)$ the subgroup
of $SL_n(R)$ generated by elementary matrices, $R$ is a $GE_n$-ring if and only $SL_n(R) = E_n(R)$. 
The question whether this latter equality holds has been the subject of investigation for many 
classes of rings in the decades following the publication of \cite{Co}. It turned out that the methods
and results are quite different for $n = 2$ and $n \geq 3$. Cohn's paper concentrated on the case $n=2$,
which has a flavour of its own and is, in a certain sense, more difficult than the case $n \geq 3$. Regarding
the latter, let me just mention a famous result by A. Suslin (see \cite{Sus}):

Theorem (Suslin, 1977) If $n \geq 3$, $R_0$ is a field or the ring of algebraic integers of an
algebraic number field, and $0 \leq k \leq m$ are integers, then the combined Laurent/polynomial 
ring $R = R_0[t_1^{\pm 1}, \ldots, t_k^{\pm 1};t_{k+1}, \ldots, t_m]$ is a $GE_n$-ring.

Suslin's theorem is in fact more general, but suffices it here to mention this special case. 
Things are quite different for $n = 2$. For instance, one has the following results which were proved by
H. Chu (see \cite{Chu}):

Theorem (Chu, 1984) Assume that $R_0$ is an integral domain.\\
(a) If the polynomial ring $R_0[t]$ is a $GE_2$-ring, then $R_0$ is a field.\\
(b) If the Laurent polynomial ring $R_0[t,t^{-1}]$ is a $GE_2$-ring, then $R_0$ is a Bezout domain.\\

Special cases of statement (b) were proved before by S. Bachmuth and H. Mochizuki, see \cite{BM}, and a 
new proof for (b) is also provided by this paper, see Corollary~\ref{Laurent} below. In particular, it follows
that $R = F[t_1^{\pm 1}, \ldots, t_k^{\pm 1}]$ is not a $GE_2$-ring for any field $F$ if $k \geq 3$. Similarly
for $R = R_0[t_1^{\pm 1}, \ldots, t_k^{\pm 1}]$ with an integral domain $R_0$ which is not a field and $k \geq 2$.
Recall that a noetherian domain $R_0$ is Bezout if and only if it is a PID. This leaves the interesting 

Question: For which PIDs $R_0$ is $R = R_0[t,t^{-1}]$ a $GE_2$-ring?

As opposed to polynomial rings, Laurent polynomial rings $R_0[t,t^{-1}]$ can be $GE_2$-rings for base rings
$R_0$ which are no fields. This was first observed by Bachmuth-Mochizuki in \cite{BM} for discrete valuation
rings $R_0$ and then generalized to valuation domains $R_0$ by Chu in \cite{Chu}. However, in general it even doesn't 
help if $R_0$ is a Euclidean domain. For instance, if $R_0 = F[t_1]$ for a field $F$, then $R = R_0[t,t^{-1}]$
is not a $GE_2$-ring by part (a) of Chu's theorem since we can write $R$ in the form $R = F[t, t^{-1}][t_1]$,
and $F[t, t^{-1}]$ is not a field. Among the remaining cases, the two most interesting ones are $R_0 = \Z$ 
and $R_0 = F[t_1, t_1^{-1}]$, where $F$ is a field. Both problems have been open for a long time.
In joint work \cite{AB} with Kai-Uwe Bux we are going to show that $\Z[t, t^{-1}]$ is in fact a $GE_2$-ring. 
As opposed to the current paper, \cite{AB} uses the help of AI in an essential way. The question whether 
$R = F[t_1, t_1^{-1}, t_2, t_2^{-1}]$ is a $GE_2$-ring was already asked in \cite{BM}. Progress with respect to
that question was only made a few months ago by V. Ionin and A. Semidetnov who showed that 
$F[t_1, t_1^{-1}, t_2, t_2^{-1}]$ is \emph{not} a $GE_2$-ring if the field $F$ admits a discrete valuation (see \cite{IS}). 
They also provided examples of matrices in $SL_2(F[t_1, t_1^{-1}, t_2, t_2^{-1}])$ which are not products of elementary matrices.
Their results heavily depend on an earlier preprint of mine (namely \cite{A}), which I never published since I
realized that it could be improved (see also Remarks~\ref{improvement}, ~\ref{improvement*} and ~\ref{Ionin} below) 
and never found the time to rewrite it. Motivated by the observation of Ionin and Semidetnov, I revisited my old preprint
and realized that the improvements I had in mind earlier together with some new ideas (see in particular Lemma~\ref{L3},
Lemma~\ref{edges} and Theorem~\ref{H unequal H'} below) show that $F[t_1, t_1^{-1}, t_2, t_2^{-1}]$
is not a $GE_2$-ring for \emph{all} fields $F$ which are no algebraic extensions of finite fields (see Theorem~\ref{fields}).
In addition, if $F$ is an algebraic extension of a field $F'$ with a given discrete valuation, various concrete
matrices in $SL_2(F'[t_1, t_1^{-1}, t_2, t_2^{-1}]) \setminus E_2(F[t_1, t_1^{-1}, t_2, t_2^{-1}])$ are exhibited, see
Theorem~\ref{algebraic extensions} and Example~\ref{Q}.

All the above mentioned results concerning the Laurent polynomial ring $F[t_1, t_1^{-1}, t_2, t_2^{-1}]$ in two variables
over a field $F$ can be found in Section~\ref{Laurent2}. They are applications of Section~\ref{notGE-2}, 
which is the central part of this paper. There we derive necessary conditions for the equation $SL_2(R[1/\pi]) = E_2(R[1/\pi])$
to hold for an integral domain $R$ with prime element $\pi \in R$, provided that a certain Assumption (A) is satisfied, which
is always the case if $R$ is noetherian or $R = R_0[t]$ and $\pi = t$, with an integral domain $R_0$ 
(see Remark~\ref{noetherian}). Under these assumptions, $\pi$ induces a discrete $\pi$-adic valuation $v$ on the field of fractions
$K$ of $R$, and we can consider the action of $SL_2(R[1/\pi])$ on the Bruhat-Tits tree $T$ of $SL_2(K)$ with respect to $v$. If we set
$H = SL_2(R[1/\pi])$ and $H' = \langle SL_2(R) \cup d SL_2(R) d^{-1} \rangle$, where 
$d = \left( \begin{array}{rr} \pi^{-1} & 0\\ 0 & 1\\ \end{array} \right)$, the action of $H$ on $T$ allows us to derive necessary 
and sufficient conditions for the equation $H = H'$ to hold, see Corollary~\ref{equivalent}. And since one easily establishes
that $E_2(R[1/\pi]) \leq H'$ (see Lemma~\ref{1/r}), this also provides necessary conditions for  $SL_2(R[1/\pi]) = E_2(R[1/\pi])$
to hold, the most important being that $R/\pi R$ is a Bezout domain. This was already discussed in \cite{A}. However, the improvements 
in the present paper allow us to exhibit many concrete elements in $H \setminus H'$ 
(see Theorem~\ref{H unequal H'}), and hence in  $SL_2(R[1/\pi]) \setminus E_2(R[1/\pi])$, if $R/\pi R$ is not Bezout. 
This is essential for the applications in Section~\ref{Laurent2}, where $R = S[t_1, t_1^{-1}, t_2, t_2^{-1}]$ 
with a discrete valuation ring $S$. The main reason for being able to produce these elements in $H \setminus H'$ is a geometric
argument about subgroups of an amalgam acting on the tree of that amalgam, see Lemma~\ref{L3} in Section~\ref{amalgams}.

One of the motivating questions for the preprint \cite{A} was the following: Given an integral domain $R$ with field of fractions $K$,
under which conditions is it true that no group $\Gamma$ with $SL_2(R) \leq \Gamma \leq SL_2(K)$ is finitely generated?
For obvious reasons, this question is only interesting for finitely generated integral domains.
One of the results of \cite{A} is that this question has an affirmative answer (i. e. all these groups $\Gamma$ are indeed not  
finitely generated) if $R = \Z[t_1, \ldots t_k]$ with $k \geq 2$ or if
$R = \F_q[t_1, \ldots t_k]$ with a finite field $\F_q$ and $k \geq 3$. Given the improvements in the current paper, the respective
proofs can be simplified and the results generalized. I will get back to this issue in a different paper.\\

{\bf Acknowledgements:} The main ideas for this paper (other than \cite{A}) were developed during my research stay at the 
University of Bielefeld in the fall of 2026, when I was a guest of the TRR 358. I want to thank the latter for its generous support. I also
very much thank my colleague Kai-Uwe Bux for his invitation, for drawing my attention to the preprint \cite{IS}, and for many stimulating 
discussions concerning $GE_2$ and other mathematical questions.\\

{\bf AI-Declaration:} No parts of this paper involved the help of AI.

\section{About subgroups of amalgams}\label{amalgams}

In this section, we consider the following set--up. The group $G$ is the free
product with amalgamation of its two subgroups $A$ and $B$, amalgamated along
their intersection $U = A \cap B$, $H$ is an arbitrary subgroup of $G$ and $H'$
is the subgroup of $H$ generated by $(A \cap H) \cup (B \cap H)$.
We use the notations
$$G = A \, *_U \, B \quad , \quad H \leq G \quad {\rm and} \quad
H' = \langle (A \cap H) \cup (B \cap H) \rangle$$
We are interested in the following

\begin{question}\label{qu} \rm
When is $H = H'$, and when is $H \neq H'$?
\end{question}

In the next section it will be explained why this question is relevant in order to decide
whether $R[1/{\pi}]$ is a $GE_2$-ring.\\
Structure theorems for subgroups of amalgams have been known in combinatorial
group theory for a long time, see for instance \cite{KS}. However,
Question~\ref{qu} is attacked in a less technical and more transparent way
by using group actions on trees. If $X$ is
a tree, we denote by $V(X)$ its set of vertices and by $E(X)$ its set of edges.
Here an edge is always understood as an unoriented geometric edge, i.e. it is identified
with a subset of cardinality 2 of $V(X)$. If a group $C$ acts (on the left) on
$X$, then we denote this action with a dot and set
$C_{\alpha} := \{ c \in C \mid c.\alpha = \alpha \}$ for any vertex or any
edge $\alpha$ of $X$. A segment $S$ of $X$ is a subtree of $X$ which has only one edge 
$e = \{x,y\}$, i.e. $E(S) = \{e\}$ and $V(S) = \{x,y\} \subseteq V(X)$. By slight abuse 
of notation we will write $S = \{x,y\}$.\\
Let us recall one of the basic results about amalgams
(cf. \cite[Chapter I, Section 4.1]{Se}).

\begin{fact}\label{fact1}
$G$ acts without inversion on a (suitable) tree $T$ with a segment $S = \{x,y\}$ as
fundamental domain (i.e. $G.e = E(T)$ with $e = \{x,y\}$, $G.x \cup G.y = V(T)$ and $G.x \neq G.y$)
such that $G_x = A$, $G_y = B$ and $G_e = U$.\\
Conversely, if a group $G'$ acts without inversion on a tree $T'$ with a segment
$S' = \{x',y'\}$ of $T'$ as fundamental domain, then
$G' = G_{x'} \, *_{G'_{e'}} \, G'_{y'}$.
\end{fact}

We now fix $T$, $S$, $e$, $x$, $y$ as in Fact~\ref{fact1}.\\
In the following sequence of three lemmas dealing with Question~\ref{qu},
the first two are similar to some well--known results. However, for the
convenience of the reader I shall give the short proofs also in these cases.

\begin{lemma}\label{L1}
Denote by $T'$ the subgraph of $T$ with edge set $H.e$ and vertex set
$H.x \cup H.y$.
\begin{itemize}
\item[(i)] If $T'$ is connected, then
$H = (A \cap H) *_{(U \cap H)} (B \cap H)$, and in particular $H = H'$.
\item[(ii)] If $A = (A \cap H)U$ and $B = (B \cap H)U$, then $T' = T$,
and hence $H = H'$ by (i).
\end{itemize}
\end{lemma}

\proof Observe that $H$ acts on $T$ with stabilizers
$H_x = G_x \cap H = A \cap H$, $H_y = B \cap H$ and $H_e = U \cap H$.
Now (i) immediately follows from the second part of Fact~\ref{fact1} if we
set $G' = H$ and $S' = S$, since here $T'$ is a tree by assumption.

In order to prove (ii), we have to show $H.e = E(T)$. Given $e' \in E(T)$,
we consider the geodesic
$\gamma = (z_0,z_1,\ldots,z_n)$ in $T$ with $z_i \in V(T)$ for all $i$,
$\{z_i,z_{i+1}\} \in E(T)$ for all $i \leq n-1$, $z_i \neq z_{i+2}$ for all
$i \leq n-2$, $\{z_0,z_1\} = e$ and
$\{z_{n-1},z_n\} = e'$. We show $e' \in H.e$ by induction on $n$. We may
assume $z_1 = x$ (the case $z_1 = y$ is similar) and $n \geq 2$. By
assumption, $H_xG_e = G_x$. Now $G_x$ acts transitively on the set of edges
containing $x$ because $S$ is a fundamental domain for the action of
$G$ on $T$. Hence there exists an $h \in H_x$ such that $h.\{z_1,z_2\} = e$.
Applying the induction hypothesis to the geodesic
$(x = h.z_1,y = h.z_2,\ldots,h.z_n)$, we obtain $h.e' \in H.e$, which
immediately implies $e' \in H.e$.
\qed

If one of the two assumptions in Lemma~\ref{L1}(ii) is not satisfied, then $H$
is "often" different from $H'$, as Lemma~\ref{L3} and Remark~\ref{improvement} below will show. 
But for an application in the next section, we will need to introduce more general subgroups
of $H$ than $H'$. This will be done as follows:\\
If $X$ is a subgraph of $T$, we set $H'(X) = \langle H_x \, \mid \, x \in V(X) \rangle$.
In particular, $H'(S) = H'$ as defined before.

\begin{lemma}\label{L2}
If $X$ is a subtree of $T$, then also $T'(X) = H'(X).X$ (i.e. $E(T'(X)) = H'(X).E(X)$ and 
$V(T'(X)) = H'(X).V(X)$) is a subtree of $T$.
\end{lemma}

\proof For each $h \in H'(X)$, we fix (for an appropriate choice of $n \in \N$) a representation
$h = h_1 \ldots h_n$ such that there exists, for each $1 \leq i \leq n$, an $x_i \in V(X)$ with 
$h_i \in H_{x_i}$. We then set $k_i = h_1 \ldots h_i$ for $0 \leq i \leq n$ with $k_0 = 1$ and
$T_h = \cup_{i=0}^n k_i.X$. It is easy to prove by induction on $j$ that $\cup_{i=0}^j k_i.X$ is
connected for all $0 \leq j \leq n$ since with $X$ also each $k_i.X$ is connected, and the intersection of 
$k_{j-1}.X$ and $k_j.X$ contains the vertex $k_{j-1}.x_j = k_j.x_j$ for $1 \leq j \leq n$.
Therefore, each $T_h$ is a subtree of $T$ which contains $X \cup h.X$ and is contained in $T'(X)$.
Now $T'(X) = \cup_{h \in H'(X)} T_h$ is a union of subtrees of $T$, and $X$ lies in the intersection
of any two members of that union. Hence also $T'(X)$ is a subtree of $T$.
\qed

We now specialize to the following situation: $(x_0, x_1, \ldots, x_m)$ is a path without backtracking
(i.e. a geodesic) in $T$ with $x_0 = x$, $x_1 = y$, and $m \in \N$.\\
Side remark: I use the definition $\N = \{1,2, \ldots \}$ so that $0 \notin \N$.\\
We define the subtree $X_m$ by
$V(X_m) = \{x_i \, \mid \, 0 \leq i \leq m \}$, $E(X_m) = \{ \{x_i, x_{i+1} \} \, \mid \, 0 \leq i \leq m-1 \}$.
Then we set $G_i = G_{x_i}$ (so that $G_0 = A$, $G_1 = B$), $H_i = G_i \cap H = H_{x_i}$ for $0 \leq i \leq m$
and $H'_m = H'(X_m) = \langle H_i \, \mid \, 0 \leq i \leq m \rangle$ (so that $H'_1 = H'$).

The next lemma is easy to prove (if one knows how to formulate it!) but it has important and non-trivial 
consequences, as we shall see in the next two sections.

\begin{lemma}\label{L3}
\begin{itemize}
\item[(i)] Assume that $a,a' \in A$, $a \notin (A\cap H)U$ and $b \in B \setminus U$. Then $aba' \notin H'$.
\item[(ii)] Assume that $a,a' \in A$, $g \in G_m \setminus G_{m-1}$ and $a.e \notin H.E(X_m)$.
Then $aga' \notin H'_m$, and, in particular, $aga' \notin H'_1 = H'$.
\end{itemize}
\end{lemma}

\proof We first note that (i) is a special case of (ii), but worth to be mentioned explicitly. In fact, for
$m=1$ we get $G_m \setminus G_{m-1} = B \setminus A = B \setminus U$, and $E(X_m) = \{e\}$. Furthermore, 
$a.e \notin H.e$ is equivalent to $a \notin HU$ and hence (since $a \in A$ and $U \leq A$) to 
$a \notin (A \cap H)U$.

So it suffices to prove (ii).
By assumption, $(x_0, x_1, \ldots, x_{m-1}, x_m)$ is a path without backtracking in $T$.
Hence also the translate $\gamma_1 = (a.x_0, a.x_1, \ldots, a.x_{m-1}, a.x_m)$ is a path without backtracking
in $T$. Note that $a.x_0 = x_0$ since $a \in G_{x_0}$ and $a.x_1 \neq x_1$ since $a.e \neq e$. Now also
$(ag.x_0, ag.x_1, \ldots, ag.x_{m-1}, ag.x_m)$ and $\gamma_2 = (ag.x_m, ag.x_{m-1}, \ldots, ag.x_1, ag.x_0)$ 
are paths without backtracking in $T$. Observe that $ag.x_m = a.x_m$ since $g \in G_m$ and 
$ag.x_{m-1} \neq a.x_{m-1}$ since, in view of $g \notin G_{m-1}$, $g.x_{m-1} \neq x_{m-1}$. 
Hence also the concatenation
$\gamma = (x_0, a.x_1, \ldots, a.x_{m-1}, a.x_m = ag.x_m, ag.x_{m-1}, \ldots, ag.x_1, ag.x_0)$
of $\gamma_1$ and $\gamma_2$ is a path without backtracking in $T$. It is, therefore, the \emph{unique} 
geodesic between $x_0$ and $ag.x_0$ in $T$. And $ag.x_0 = aga'.x_0$ since $a' \in A = G_{x_0}$. 
By assumption, the edge $a.e = \{x_0, a.x_1\}$ is not an element of $H.E(X_m)$.  
Hence $\gamma$ is not a path in $T'(X_m) = H'_m.X_m$. But $T'(X_m)$ is a subtree
of $T$ by Lemma~\ref{L2}. So if we had $aga' \in H'_m$, then there were a geodesic in $T'(X_m)$ 
different from $\gamma$ connecting $x_0$ and $aga'.x_0= ag.x_0$. But that's impossible in the tree $T$,
and hence $aga' \notin H'_m$.
\qed

\begin{remark}\label{improvement} \rm
\begin{itemize}
\item[(a)] In the applications we will discuss in the following sections, $a' = a^{-1}$ and $a \in A$ is chosen such
that $h = aba^{-1}$, respectively, $h = aga^{-1}$ is an element of $H$. If the assumptions of Lemma~\ref{L3}
are satisfied, then we will not only have shown $H \neq H'$ but we will have explicitly constructed an element
$h \in H \setminus H'$.
\item[(b)] Lemma~\ref{L3} above significantly improves Lemma 2.5 and Lemma 2.6 in my preprint \cite{A}.
In Lemma 2.5 of \cite{A}, the element $h = aba^{-1}$ already shows up and is used in an indirect way to prove that $H \neq H'$
($H'$ is called $H_0$ in \cite{A}). But the proof of Lemma 2.5 in \cite{A} is unnecessary complicated and does not yield that the 
stated conditions are already sufficient to deduce $h \notin H'$. Under the stronger condition $a \notin HB$ 
(keeping $a \in A$ and $b \in B \setminus U$) it is then shown in Lemma 2.6 of \cite{A} that $h = aba^{-1}$ is not an element of $H'$. 
But in the applications, it is (much) more convenient to verify the weaker condition $a \notin (A \cap H)U$.
\item[(c)] The generalization in part (ii) of Lemma~\ref{L3}, which is new and was not mentioned in \cite{A}, allows greater
flexibility in order to construct elements in $H \setminus H'$. This will be used in Section~\ref{notGE-2} below.
\end{itemize}
\end{remark}

\section{Non--elementary generation of $SL_2(R[1/{\pi}])$}
\label{notGE-2}

Let $R$ be an integral domain with field of fractions $K$
and $\pi \in R$ a prime element.
In this section we shall deduce some necessary conditions for $SL_2(R[1/{\pi}])$
to be generated by elementary matrices. We shall use the following notations:
$$E_{12}(r) := \left( \begin{array}{rr} 1 & r\\ 0 & 1\\ \end{array} \right) , \quad
E_{21}(r) := \left( \begin{array}{rr} 1 & 0\\ r & 1\\ \end{array} \right)  \quad
{\rm for} \ {\rm any} \  r \in R$$
and then $E_{12}(R) := \{ E_{12}(r) \mid r \in R \}$,
$E_{21}(R) := \{ E_{21}(r) \mid r \in R \}$ as well as
$E_2(R) := \langle E_{12}(R) \cup E_{21}(R) \rangle $. For any two $\alpha, \beta
\in K^*$, we define
$d(\alpha,\beta) := \left( \begin{array}{rr} \alpha & 0\\ 0 & \beta\\ \end{array}
\right) \in GL_2(K)$.

The following observation concerning the ring $R[1/r]$ is elementary but useful.
It was already successfully applied in \cite{BM}.

\begin{lemma}\label{1/r}
For any $r \in R$ with $r \neq 0$ we obtain the following:
\begin{itemize}
\item[(i)] $E_2(R[1/r]) = \langle E_2(R) \cup \{ E_{12}(1/r) \} \rangle$
\item[(ii)] $E_2(R[1/r]) \leq \langle SL_2(R) \cup d(1/r,1)SL_2(R)d(r,1)
\rangle \leq SL_2(R[1/r])$
\end{itemize}
\end{lemma}

\proof (i) follows from the well--known identity
$$\large{(}E_{12}(1/r)E_{21}(-r)E_{12}(1/r)\large{)}\large{(}E_{12}(-1)
E_{21}(1)E_{12}(-1)\large{)} = d(1/r,r)$$ together with
$d(1/r,r)^nE_{12}(R)d(1/r,r)^{-n} = E_{12}(r^{-2n}R)$ and
$d(1/r,r)^{-n}E_{21}(R)d(1/r,r)^n = E_{21}(r^{-2n}R)$ 
for all integers $n$.\\
The first inclusion in (ii) follows immediately from (i) since $d(1/r,1)E_{12}(1)d(r,1) = E_{12}(1/r)$, 
and the second is obvious.
\qed \\

So $SL_2(R[1/r])$ can only be generated by elementary matrices if it is also
generated by $SL_2(R) \cup d(1/r,1)SL_2(R)d(r,1)$. In order to answer the question whether
$SL_2(R[1/r]) = \langle SL_2(R) \cup d(1/r,1)SL_2(R)d(r,1) \rangle$ we will now 
apply the results from Section~\ref{amalgams}. More precisely,
we shall do this when $r = \pi$ is a prime element of $R$ in order to have
a nice action of $SL_2(R[1/r])$ on a suitable Bruhat--Tits tree (see
Fact~\ref{BTtree} below).
Before we can introduce the latter, we need the following assumption:\\

{\bf Assumption (A):} The prime element $\pi \in R$ satisfies
$\bigcap_{n \geq 0}\pi^nR = \{0\}$.

\begin{remark}\label{noetherian} \rm
Assumption (A) is automatically satisfied if 
$R$ is the polynomial ring $R = R_0[t]$, where $R_0$ is an integral domain, and $\pi = t$.
It is also satisfied for any noetherian domain $R$: If there existed $0 \neq r \in R$
with $r \in (\pi^n)$ for all integers $n \geq 0$, then there also existed elements 
$r_n \in R\setminus \{0\}$ with $r = \pi^nr_n$ for all $n$, which yielded an infinite strictly
ascending chain of ideals $(r_0) \subset (r_1) \subset \ldots (r_n) \subset (r_{n+1}) \subset \ldots$.
However, this is impossible in a noetherian ring.
\end{remark}

Now let (A) be satisfied for a fixed prime $\pi \in R$. We define a $\pi$--adic
valuation $v = v_{\pi}$ on $K$ in the usual way. For any $r \in R \setminus
\{0\}$, we set $v(r) := \max\{n \geq 0 \mid r \in (\pi^n)\}$, which exists
in view of (A). We further define $v(r/s) := v(r) - v(s)$ for $r, s \in
R \setminus \{0\}$ and $v(0) := \infty$. It is immediately verified that $v$
is thus a well-defined \emph{discrete valuation} on $K$. We denote by $\cO$ the associated
discrete valuation ring $\cO = \{\alpha \in K \mid v(\alpha) \geq 0 \}$, by
$\cP = \pi\cO$ its maximal ideal and by ${\cO}^* = \cO \setminus \cP$ its
group of units. Note that $\cO \cap R[1/\pi] = R$, $\cP \cap R[1/\pi] = \pi R$ and
$\cO^* \cap R[1/\pi] = R \setminus \pi R $.

Our reference for the following statements is again Serre's book;
cf. \cite[Chapter II, Section 1]{Se}. However, our vector space in this context will
always be the left $K$-vector space $K^2$, with columns as elements.

\begin{fact}\label{BTtree}
There is a tree $T= T(K,v)$, the Bruhat-Tits tree of $G = SL_2(K)$ with respect 
to the discrete valuation $v$ on $K$, together with an action of $G' = GL_2(K)$
on it such that:
\begin{itemize}
\item[(i)] $G'$ acts vertex-transitively on $T$.
\item[(ii)] This action restricted to $G = SL_2(K)$ is edge-transitive, without inversion, 
and every segment of $T$ is a fundamental domain for the action of $G$ on $T$.
 \item[(iii)] There exists a vertex $x_0 \in V(T)$ such that $G_{x_0} = SL_2(\cO)$
and $G'_{x_0} = \langle d(\pi,\pi) \rangle GL_2(\cO)$.
\item[(iv)] If we set $d := d(\pi^{-1},1)$ and $x_i := d^i.x_0$ for $i \in \Z$, then 
$e_i := \{x_i,x_{i+1}\} \in E(T)$, $G_{x_i} = d^iSL_2(\cO)d^{-i}$ and 
$G'_{x_i} = \langle d(\pi, \pi) \rangle d^i GL_2(\cO) d^{-i}$ for all $i \in \Z$.
\item[(v)] $c.x_0 = x_1$ and $c.x_1 = x_0$ for 
$c =  \left( \begin{array}{rr} 0 & \pi^{-1}\\ -1 & 0\\ \end{array} \right) \in G'$.
\end{itemize}
\end{fact}

The statements about the $x_i$ can easily be verified if one keeps in mind how the vertices
of $T$ are defined, namely as lattice classes $[L] = \{\lambda L \mid \lambda \in K^*\}$ for
sublattices (= $\cO$-submodules of rank 2) $L$ of the $K$-vector space $K^2$. Then $x_i = [L_i]$
with $L_i = \pi^{-i}\cO \epsilon_1 \oplus \cO \epsilon_2$ if $\{\epsilon_1, \epsilon_2\}$ is
the canonical basis of $K^2$.\\
From now on, for the rest of this section, the following \textbf{notations} will be used:
$$x = x_0, \, y = x_1, \, e = e_0 = \{x,y\}; \, A = G_x = SL_2(\cO), \, A' = GL_2(\cO),$$
$$B = G_y =  dAd^{-1} = SL_2\left( \begin{array}{rr} \cO & \pi^{-1} \cO\\ \pi \cO & \cO\\ \end{array} \right), \, 
B' = GL_2\left( \begin{array}{rr} \cO & \pi^{-1} \cO\\ \pi \cO & \cO\\ \end{array} \right)$$
$$U = G_e = A \cap B = SL_2\left(\begin{array}{rr} \cO & \cO\\ \pi \cO & \cO\\ \end{array} \right), \,
U' = GL_2\left(\begin{array}{rr} \cO & \cO\\ \pi \cO & \cO\\ \end{array} \right)$$
$$H = SL_2(R[1/\pi]), \, H' = \langle (SL_2(R) \cup dSL_2(R)d^{-1} \rangle = \langle (A \cap H) \cup (B \cap H) \rangle$$

\begin{cor}\label{stabilizers}
\begin{itemize}
\item[(i)] $G = A \, *_U \, B$.
\item[(ii)] $G'_x = \langle d(\pi, \pi) \rangle A'$ and $G'_y = \langle d(\pi, \pi) \rangle B'$
\item[(iii)] $G'_x \cap G'_y = \langle d(\pi, \pi) \rangle (A' \cap B') = \langle d(\pi, \pi) \rangle U'$,
$[G'_e : (G'_x \cap G'_y)] = 2$ and $G'_e = \langle d(\pi, \pi) \rangle U' \cup c \langle d(\pi, \pi) \rangle U'$.
\end{itemize}
\end{cor}

\proof (i) follows immediately from Fact~\ref{fact1} and Fact~\ref{BTtree}.\\
(ii) follows from parts (iii) and (iv) of Fact~\ref{BTtree}.\\
(iii) If $g \in G'_x \cap G'_y$, then by part (ii), there exist $m,n \in \Z$, $a' \in A'$ and $b' \in B'$
such that $g = d(\pi, \pi)^m a' = d(\pi, \pi)^n b'$. Since $\det(a')$ and $\det(b')$ are elements of $\cO^*$,
we must have $m = n$. It follows that $a' = b' \in A' \cap B' = U'$ and 
$g = d(\pi, \pi)^m a' \in \langle d(\pi, \pi) \rangle U'$.\\
$G'_e$ acts non-trivially on the 2-element set $\{x,y\}$. The kernel of this action is $G'_x \cap G'_y$, and 
$c$ is not an element of this kernel by part (v) of Fact~\ref{BTtree}. It follows that $[G'_e : (G'_x \cap G'_y)] = 2$,
and $G'_e = (G'_x \cap G'_y) \cup c(G'_x \cap G'_y)$.
\qed \\

The next result will be used in the proof of Theorem~\ref{H unequal H'} below.

\begin{lemma}\label{edges}
If $a \in A$ and $a \notin (A\cap H)U$, then $a.e \notin H.e_i$ for all $i \in \Z$, where $e_i = d^i.e$
as in part (iv) of Fact~\ref{BTtree}.
\end{lemma}

\proof Suppose there exist $i \in \Z$ and $h \in H$ such that $a.e = h.e_i = (hd^i).e$. Then $a \in hd^iG'_e$, 
and it follows from part (iii) of Corollary~\ref{stabilizers} that there exist $m \in \{0,1\}$, $n \in \Z$ and $u \in U'$
with $a = hd^ic^md(\pi,\pi)^nu$. Recall that $\det(a) = \det(h) = 1$ and $\det(u) \in \cO^*$. From the definition 
of $d$, $d(\pi,\pi)$ and $c$ we deduce that $\det(d^ic^md(\pi,\pi)^n) = \pi^j$ for some $j \in \Z$. Hence $1 = \pi^j \det(u)$
implies $j = 0$ and $\det(u) = 1$. Therefore, $u \in U$ and $d^ic^md(\pi,\pi)^n \in SL_2(R[1/\pi]) = H$. It follows that
$a = h(d^ic^md(\pi,\pi)^n)u \in HU \cap A$. But $HU \cap A = (A \cap H)U$ since $U \leq A$. So we get $a \in (A \cap H)U$,
which contradicts our assumption. Therefore, $a.e \notin H.e_i$ for all $i \in \Z$.
\qed

We will now derive necessary and sufficient criteria for the equation $H = H'$ to be true in our present context.
Recall that a commutative ring is called Bezout if all its finitely generated ideals are principal, which is equivalent 
to saying that every ideal generated by two elements is principal. A noetherian domain is Bezout if and only if it is a PID. 
We set $\overline{R} := R/\pi R$, which is an integral domain since $\pi R$ is a prime ideal of $R$. 
For $r \in R$ we set $\overline{r} = r + \pi R \in \overline{R}$.
Then there is a canonical homomorphism $\phi : SL_2(R) \longrightarrow SL_2(\overline{R})$ defined by
reduction mod $\pi$, i.e. if $M = (r_{ij})_{1 \leq i,j \leq 2} \in SL_2(R)$, then 
$\phi(M) = (\overline{r_{ij}})_{1 \leq i,j \leq 2} \in SL_2(\overline{R})$. Note that $\phi(E_2(R)) = E_2(\overline{R})$, but
$\phi$ need not be surjective.

We start by stating and proving a sufficient criterion for $H = H'$. We continue to assume that $R$ and $\pi$ satisfy
the Assumption (A) formulated above. Recall that $d = d(\pi^{-1},1) \in GL_2(R[1/\pi])$.

\begin{theo}\label{H=H'}
If $\overline{R} = R/\pi R$ is a Bezout domain and the canonical homomorphism 
$\phi : SL_2(R) \rightarrow SL_2(\overline{R})$ is surjective,
then $SL_2(R[1/\pi]) = \langle SL_2(R) \cup dSL_2(R)d^{-1} \rangle$. Moreover, 
$SL_2(R[1/\pi]) = SL_2(R) \, *_V \, dSL_2(R)d^{-1}$, where 
$V = SL_2(R) \cap dSL_2(R)d^{-1} = SL_2( \left( \begin{array}{rr} R & R\\ \pi R & R\\ \end{array} \right))$.
\end{theo}

\proof Under the given assumptions, we shall show (using the notations introduced above) that $A = (A \cap H)U$ 
and $B = (B \cap H)U$. Then the claim will follow from Lemma~\ref{L1}. 
So, first, given any
$a = \left( \begin{array}{rr} \alpha & *\\ \beta & *\\ \end{array} \right)
\in A = SL_2(\cO)$, we have to find an
$h = \left( \begin{array}{rr} \ * & *\\ r & s\\ \end{array} \right) \in
A \cap H = SL_2(R)$ such that $ha \in U$, i.e. such that
$r\alpha + s\beta \in \cP$. Since $\alpha, \beta \in \cO$, there exists
$\epsilon \in R \cap {\cO}^* = R \setminus \pi R$ such that $p := \epsilon \alpha, q := \epsilon \beta$ 
are both elements of $R$. Denote by ${\overline p}$ and ${\overline q}$ the respective images in
$\overline{R}$. Because this ring is Bezout by assumption, $({\overline p},{\overline q})$
is a prinicipal ideal, i.e. $({\overline p},{\overline q}) = (\delta)$ for some
$\delta \in \overline{R}$. Note that $\delta \neq {\overline 0}$ since
$\cO = \alpha \cO + \beta \cO = p\cO + q\cO$.
Set $\lambda := {\overline q}/\delta, \,  \mu := -{\overline p}/\delta \in \overline{R}$.
Then $(\lambda,\mu) = ({\overline 1})$, and we can find a matrix
$ \left( \begin{array}{rr} \ * & *\\ \lambda & \mu \\ \end{array} \right) \in
SL_2(\overline{R})$. By assumption, this matrix has a preimage
$ \left( \begin{array}{rr} \ * & *\\ r & s\\ \end{array} \right)$ in $SL_2(R)$;
we call this preimage $h$. Now by construction,
$\delta({\overline r}{\overline p} + {\overline s}{\overline q}) =
\delta \lambda {\overline p} + \delta \mu {\overline q} =
{\overline q}{\overline p} - {\overline p}{\overline q} = {\overline 0}$.
Since $\delta \neq \overline{0}$ and $\overline{R}$ is an integral domain, this
implies $\overline{r} \overline{p} + \overline{s} \overline{q} = \overline{0}$.
It follows that $\epsilon(r\alpha + s\beta) = rp + sq \in \pi R$, 
and hence also $r\alpha + s\beta \in \cP = \pi \cO$, because
$\epsilon \in {\cO}^*$. This proves that $ha \in U$.

Next, we want to establish $B = (B \cap H)U$. This equation is equivalent to 
$d^{-1}Bd = d^{-1}(B \cap H)U d$.
Now $d^{-1}Bd = A$ and $H$ is normalized by $d^{-1}$. Hence what we have to show is
$A = (A \cap H) d^{-1} U d$. Note that 
$d^{-1} U d = SL_2\left(\begin{array}{rr} \cO & \pi \cO \\ \cO & \cO\\ \end{array} \right)$.
So for given $a = \left( \begin{array}{rr} * & \alpha \\ * & \beta \\ \end{array} \right) \in A$ 
we have to prove that there exists 
$\left( \begin{array}{rr} \ r & s\\ * & *\\ \end{array} \right) \in SL_2(R)$
such that $r \alpha + s \beta \in \cP$. But this can be shown precisely as 
in the first part of this proof.
\qed \\

Applying Theorem~\ref{H=H'} we provide a new proof for two special cases which have been known before.

\begin{cor}\label{Dedekind}
Let $R$ be a ring which is either a Dedekind domain or of the form
$R = R_0[t]$ with a Bezout domain $R_0$. Let $\pi$ be an arbitrary
prime element of $R$ in the first case and $\pi = t$ in the second case.
Then $SL_2(R[1/\pi]) = \langle SL_2(R) \cup d SL_2(R) d^{-1} \rangle$, and, moreover
$$SL_2(R[1/\pi]) = SL_2(R) \, *_V \,
SL_2\left( \begin{array}{rr} \ R & \pi^{-1}R \\ \pi R & R \\ \end{array} \right)
 \ {\rm with} \
V = SL_2\left( \begin{array}{rr} \ R & R\\ \pi R & R \\ \end{array} \right)$$
\end{cor}

\proof $\overline{R} = R/\pi R$ is a field in the first, and $\overline{R} = R_0$ 
in the second case. In both cases, $\overline{R}$ is Bezout, in the first case trivially,
and in the second case by assumption. Also $\phi : SL_2(R) \longrightarrow SL_2(\overline{R})$
is surjective in both cases. In the first, since $SL_2(\overline{R}) = E_2(\overline{R})$ because
$\overline{R}$ is a field. And in the second, since $\overline{R} = R_0$ is a subring of $R = R_0[t]$,
and the restriction of $\phi$ to $SL_2(R_0)$ is the identity. So the claim in both cases
follows immediately from Theorem~\ref{H=H'}.
\qed \\

For Dedekind rings, a different proof of Corollary~\ref{Dedekind} is given
in \cite[Chapter II, Section 1.4]{Se}. (It is stated there only for
$R = {\mathbb Z}$ but could be generalized.) The result about the Laurent
polynomial ring $R_0[t,t^{-1}]$ is essentially Theorem 2 in \cite{BM}.\\

We are now turning to the central objective of this section, namely analyzing 
what happens if one of the two assumptions stated in Theorem~\ref{H=H'}
is not satisfied. If $\overline{R}$ is not Bezout, we will make use of the 
following easy fact from commutative algebra:\\

\begin{lemma}\label{lprincipal}
Let $S$ be an integral domain and $r_1, r_2, s_1, s_2 \in S$ with $r_1s_2 \neq 0$ and
$r_1s_1 = r_2s_2$. Then $(r_1, r_2)$ is a principal ideal of $S$ if and only if $(s_1, s_2)$ is.
\end{lemma}

\proof By symmetry we may assume that $(r_1,r_2) = (d)$ with $d \in R$.
Then $d \neq 0$ (since $r_1 \neq 0$), and $u_1 := r_1/d \in R$ as well as
$u_2 := r_2/d \in S$. Also there exist $c_1, c_2 \in S$ with $c_1r_1 + c_2r_2 = d$,
hence $c_1u_1 + c_2u_2 = 1$. We claim that $(s_1,s_2) = (c_1s_2 + c_2s_1)$. So we have
to show $s_1, s_2 \in (c_1s_2 + c_2s_1)$. Recall that $r_1s_1 = r_2s_2$, hence $u_1s_1 = u_2s_2$.
So we obtain 
$s_1 = (c_1u_1 + c_2u_2)s_1 = c_1u_1s_1 + c_2u_2s_1 = c_1u_2s_2 + c_2u_2s_1 = u_2(c_1s_2 + c_2s_1)$ and
$s_2 = (c_1u_1 + c_2u_2)s_2 = c_1u_1s_2 + c_2u_2s_2 = c_1u_1s_2 + c_2u_1s_1 = u_1(c_1s_2 + c_2s_1)$. 
This proves the claim.
\qed \\

We are now in a position to prove the main theorem of this section.

\begin{theo}\label{H unequal H'}
We maintain that $(R, \pi)$ satisfies Assumption (A) and keep using the notations
introduced after Fact~\ref{BTtree}. If $\overline{R} = R/\pi R$ is not Bezout, we choose
elements $r_1, r_2 \in R$ such that $(\overline{r_1}, \overline{r_2})$ is not a principal
ideal of $\overline{R}$. If $\phi : SL_2(R) \longrightarrow SL_2(\overline{R})$ is not surjective, 
we choose $r_1, r_2 \in R$ such that there exists a matrix $k = \left( \begin{array}{rr}
{\overline r_2} & *\\ {\overline r_1} & *\\ \end{array} \right) \in SL_2(\overline{R})$ with
$k \not\in {\rm im}\, \phi$. Then we obtain:
\begin{itemize}
\item[(i)] $r_1, r_2 \in \cO^*$, $\, a = \left( \begin{array}{rr}
1 & 0\\ r_1/r_2 & 1\\ \end{array} \right) \in A = SL_2(\cO)$ and $a \notin (A \cap H)U$.
\item[(ii)] If $z \in R[1/\pi] \setminus R$ and $m = -v(z) \in \N$, we set 
$g = \left( \begin{array}{rr} 1 & r_2^2z\\ 0 & 1\\ \end{array} \right)$. Then 
$$M(r_1,r_2;z) := aga^{-1} = \left( \begin{array}{rr}
1 - r_1r_2z & r_2^2z\\ -r_1^2z & 1 + r_1r_2z \\ \end{array} \right)$$ 
is an element of $H = SL_2(R[1/\pi])$ but not of $H'_m$, where the latter is defined
as in Lemma~\ref{L3}. In particular, 
$M(r_1,r_2;z) \notin H'_1 = H' = \langle SL_2(R) \cup d SL_2(R) d^{-1} \rangle$, 
where again $d = d(\pi^{-1},1) = \left( \begin{array}{rr} \pi^{-1} & 0\\ 0 & 1\\ \end{array}
\right) \in GL_2(R[1/\pi])$. It follows that $M(r_1,r_2;z) \in SL_2(R[1/\pi]) \setminus E_2(R[1/\pi])$.
\end{itemize}
\end{theo}

\proof (i) If we had $\overline{r_1} = \overline{0}$ or $\overline{r_2}= \overline{0}$, then
$(\overline{r_1}, \overline{r_2})$ were a principal ideal of $\overline{R}$ and we had
$k \in E_2(\overline{R}) \subseteq {\rm im} \, \phi$, contradicting our assumptions. Hence
$r_1, r_2 \in R \setminus \pi R = R \cap \cO^*$, which implies $r_1/r_2 \in \cO^*$ and $a \in A$.

Suppose $a \in (A \cap H)U$. Then, as in the proof of Theorem~\ref{H=H'}, there exists
$h = \left( \begin{array}{rr} \ * & *\\ r & s \\ \end{array} \right) \in SL_2(R)$
such that $ha \in U$. This implies $r + s r_1/r_2 \in \cP$, hence
$rr_2 + sr_1 \in \cP \cap R = \pi R$ and thus
${\overline r}{\overline r_2} + {\overline s}{\overline r_1} = {\overline 0} \in \overline{R}$. 
However, this contradicts our choice of $r_1$ and $r_2$ in both cases.
First, ${\overline r}{\overline r_2} = - {\overline s}{\overline r_1}$ and
Lemma~\ref{lprincipal} imply that $({\overline r_1}, {\overline r_2})$ is principal
because $({\overline r},-{\overline s}) = ({\overline 1})$ is principal.
Secondly, if ${\overline r}{\overline r_2} + {\overline s}{\overline r_1} = {\overline 0}$,
then $\phi(h)k$ is of the form $\phi(h)k =
\left( \begin{array}{rr} \ * & *\\ {\overline 0} & * \\ \end{array} \right)$.
Hence $\phi(h)k \in E_2(\overline{R}) \subseteq {\rm im} \, \phi$, implying
$k \in {\rm im} \, \phi$. Therefore, we must have $a \notin (A\cap H)U$ in both cases.

(ii) Since $z \in R[1/\pi] \setminus R$, it is of the form $z = \epsilon/\pi^m$ with 
$\epsilon \in R \setminus \pi R = R[1/\pi] \cap \cO^*$ and $m \in \N$. It follows that
$v(z) = v(r_2^2z) = -m$ since also $r_2 \in \cO^*$. We now consider, for $0 \leq i \leq m$, 
the vertices $x_i \in V(T)$ and, for $i \leq m-1$, edges $e_i = \{x_i, x_{i+1} \} $ 
as in part (iv) of Fact~\ref{BTtree}. Then
$G_{x_i} = d^i SL_2(\cO) d^{-i} = SL_2\left( \begin{array}{rr} \cO & \pi^{-i} \cO\\ \pi^i \cO & \cO\\ \end{array} \right)$.
In particular, $G_{x_i} \neq G_{x_j}$ and hence $x_i \neq x_j$ for all $i \neq j$. It follows that
$\gamma = (x_0, x_1, \ldots, x_m)$ is a path without backtracking in $T$ with $x_0 = x$ and $x_1 = y$. 
We now apply Lemma~\ref{L3}. We again set $G_i = G_{x_i}$ and note that $g \in G_m \setminus G_{m-1}$ since
$v(r_2^2z) = -m$ and $v(\alpha) \geq -m + 1$ for all $\alpha \in \pi^{-(m-1)} \cO$. Recall that the
subtree $X_m$ of $T$ is defined by $V(X_m) = \{ x_i \mid \, 0 \leq i \leq m \}$ and 
$E(X_m) = \{ e_i \mid \, 0 \leq i \leq m-1 \}$, with $e_0 = e = \{x,y\}$. By Lemma~\ref{edges} and part (i)
we have $a.e \notin H.e_i$ for all $i$, and hence $a.e \notin H.E(X_m)$. It now follows from Lemma~\ref{L3}
that $M(r_1,r_2;z) = aga^{-1} \notin H'_m$. Since $H'_1 = H' \leq H'_m$, this implies $M(r_1,r_2;z) \notin H'$.
But, obviously, $aga^{-1} = \left( \begin{array}{rr}
1 - r_1r_2z & r_2^2z\\ -r_1^2z & 1 + r_1r_2z \\ \end{array} \right) \in H = SL_2(R[1/\pi])$. And since
$E_2(R[1/\pi]) \leq H'$ by part (ii) of Lemma~\ref{1/r}, we have established that 
$M(r_1,r_2;z) \in SL_2(R[1/\pi]) \setminus E_2(R[1/\pi])$.
\qed

Theorem~\ref{H=H'} and Theorem~\ref{H unequal H'} immediately imply

\begin{cor}\label{equivalent}
If the pair $(R, \pi)$ satisfies Assumption (A), then the following two statements are equivalent:
\begin{itemize}
\item[(1)] $SL_2(R[1/\pi]) = \langle SL_2(R) \cup dSL_2(R)d^{-1} \rangle$
\item[(2)] $R/\pi R$ is a Bezout domain and the canonical homomorphism
$\phi: SL_2(R) \rightarrow SL_2(R/\pi R)$ is surjective. \qed
\end{itemize}
\end{cor}

\begin{remark}\label{improvement*} \rm
Corollary~\ref{equivalent} is Theorem 3.4 in \cite{A}. In the proof of the (more important)
implication (1) $\Rightarrow$ (2) the matrix which is now called $M(r_1,r_2;z)$ was already used with
$z = 1/\pi$. However, due to the deficiencies of Lemma 2.5 in \cite{A} (see also Remark~\ref{improvement}
above), this just yielded an indirect proof of $H \neq H'$ but did not yet establish that $M(r_1,r_2;1/\pi)$
itself is not an element of $H'$ (and hence also not an element of $E_2(R[1/\pi]))$. And for the proof of 
Theorem~\ref{algebraic extensions} in the next section, it will be essential that Theorem~\ref{H unequal H'} yields 
$M(r_1,r_2;z) \notin E_2(R[1/\pi])$ for \emph{all} $z \in R[1/\pi] \setminus R$. Even 
$M(r_1,r_2;1/\pi^m) \notin E_2(R[1/\pi])$ for $m > 1$ could not have been easily deduced from the results
of \cite{A}. It is due to part (ii) of Lemma~\ref{L3} and Lemma~\ref{edges} that this can be done now.
\end{remark}

Let me explicitly state an interesting consequence of our discussion, which immediately follows from
Corollary~\ref{equivalent} and Lemma~\ref{1/r}:

\begin{cor}\label{notGE2}
If $R$ is an integral domain and $\pi \in R$ a prime element satisfying
Assumption (A), then $SL_2(R[1/\pi]) \neq E_2(R[1/\pi])$ whenever $R/\pi R$
is not Bezout or the canonical homomorphism $SL_2(R) \rightarrow
SL_2(R/\pi R)$ is not surjective. \qed
\end{cor}

One remarkable feature about Corollary~\ref{notGE2} is that $R[1/\pi]$ cannot
be a $GE_2$--ring in the sense of Cohn (cf. \cite{Co}), no matter how "nice"
$R$ is, if the quotient ring $R/\pi R$ does not have the stated properties.
So, in particular, the $GE_2$--property is not preserved by the process of
"localization", by which we mean the transition from a ring to one of its
rings of fractions. This is well demonstrated by the following example. 

\begin{example}\label{local} \rm
Let $R$ be a noetherian regular local ring of Krull dimension $\geq 3$.
(Take for instance the localization $R = S_{\cM}$ of the polynomial ring
$S = F[t_1,t_2,t_3]$ over a field $F$ at the maximal ideal
$\cM = (t_1,t_2,t_3)$.) Because $R$ is local, $SL_2(R) = E_2(R)$.
However, for any prime element $\pi \in R$ (and $R$ has a
lot of prime elements since it is a unique factorization domain),
$R/\pi R$ has Krull dimension $\geq 2$. Therefore, $R/\pi R$ is not a PID, hence not a Bezout
domain (recall that for a noetherian domain the properties Bezout and PID are equivalent), 
and so $SL_2(R[1/\pi]) \neq E_2(R[1/\pi])$ by Corollary~\ref{notGE2}.
\end{example}

A special case of Corollary~\ref{notGE2} is obtained if $R = R_0[t]$ is the
polynomial ring in one variable over an integral domain $R_0$ and $\pi = t$,
in which case Assumption (A) is clearly satisfied and the canonical
homorphism $SL_2(R) \rightarrow SL_2(R/\pi R) = SL_2(R_0)$ always surjective.
So we recover the following result about Laurent polynomial rings which was
partly deduced by Bachmuth-Mochizuki in \cite {BM}
and first proved in the generality we state it here by H. Chu (cf. \cite{Chu}).

\begin{cor}\label{Laurent}
If $R_0$ is an integral domain which is not Bezout, then
$SL_2(R_0[t,t^{-1}]) \neq E_2(R_0[t,t^{-1}])$. \qed
\end{cor}
As mentioned in the Introduction, this leaves the question for which Bezout domains $R_0$
the Laurent polynomial ring $R_0[t, t^{-1}]$ is a $GE_2$-ring. Interesting special cases arise
if $R_0 = \Z$ or if $R_0$ is the Laurent polynomial ring $R_0 = F[t_1, t_1^{-1}]$ in one variable over a 
field $F$. In the next section, we will show that, for most fields $F$,  $F[t_1, t_1^{-1}, t_2, t_2^{-1}]$
is \emph{not} a $GE_2$-ring.

\section{Non-elementary generation of $SL_2(F[t_1, t_1^{-1}, t_2, t_2^{-1}])$}
\label{Laurent2}

We will now apply Theorem~\ref{H unequal H'} in the following situation:
$F$ is a field, $\nu$ is a discrete valuation on $F$, normalized such that $\nu(F^*) = \Z$,
$S = \{ \alpha \in F \, \mid \, \nu(\alpha) \geq 0 \}$ the corresponding discrete valuation ring,
$\pi \in S$ a prime element, i.e. $\nu(\pi) = 1$, $R = S[t_1, t_1^{-1}, t_2, t_2^{-1}]$ the Laurent
polynomial ring in 2 variables over $S$ and $K = F(t_1,t_2)$ the function field in 2 variables over $F$.
We will also consider the residue field $f = S/\pi S$. Reducing the coefficients of the Laurent
polynomials modulo $\pi$ defines a surjective ring homomorphism 
$\psi : R \longrightarrow f[t_1, t_1^{-1}, t_2, t_2^{-1}]$ with $\ker \psi = \pi R$. It follows that
$\overline{R} = R/ \pi R$ is an integral domain. Hence $\pi$ is also a prime element of $R$. Obviously,
$S[1/\pi] = F$, $R[1/\pi] = F[t_1, t_1^{-1}, t_2, t_2^{-1}]$ and $K$ is the field of fractions of $R$.
As in Section~\ref{notGE-2}, the prime element $\pi$ of $R$ gives rise to a discrete valuation $v = v_{\pi}$
on $K$. 
Specializing to this situation, Theorem~\ref{H unequal H'} now easily implies:

\begin{cor}\label{discreteLaurent}
If $F$ is a field with discrete valuation $\nu$ and $z \in F$ satisfies $\nu(z) < 0$, then
$$M(t_1-1,t_2-1;z) = \left( \begin{array}{rr}
1 - (t_1-1)(t_2-1)z & (t_2-1)^2z\\ -(t_1-1)^2z & 1 + (t_1-1)(t_2-1)z \\ \end{array} \right)$$
is an element of $SL_2(F[t_1, t_1^{-1}, t_2, t_2^{-1}]) \setminus E_2(F[t_1, t_1^{-1}, t_2, t_2^{-1}])$.
In particular, $F[t_1, t_1^{-1}, t_2, t_2^{-1}]$ is not a $GE_2$-ring.
\end{cor}

\proof As mentioned above, in this application we consider the ring $R = S[t_1, t_1^{-1}, t_2, t_2^{-1}]$,
where $S \subset F$ is the discrete valuation ring associated with $\nu$,
together with an element $\pi \in S$ satisfying $\nu(\pi) = 1$. $\pi$ is then a prime element of $R$, and
$\overline{R} = R/\pi R$ can be identified with $f[t_1, t_1^{-1}, t_2, t_2^{-1}]$, where $f$ is the residue
field $f = S/\pi S$. Since $R$, being a finitely generated $S$-algebra, is a noetherian domain, 
Assumption (A) is satisfied, see Remark~\ref{noetherian}.
It is an easy exercise to verify that the ideal $(t_1 - 1, t_2 - 1)$ of $f[t_1, t_1^{-1}, t_2, t_2^{-1}]$
is not principal. And $\nu(z) < 0$ implies $v(z) < 0$ for the $\pi$-adic valuation $v$ on $K = F(t_1,t_2)$.
Therefore, $z \in R[1/\pi] \setminus R$, and the claim immediately follows from Theorem~\ref{H unequal H'}. 
\qed

\begin{remark}\label{Ionin} \rm
 Ionin and Semidetnov realized that the results of my preprint \cite{A} can be applied in order to deduce that
 $F[t_1, t_1^{-1}, t_2, t_2^{-1}]$ is not a $GE_2$-ring if the field $F$ admits a discrete valuation; see \cite{IS}. 
 They also showed that the matrix which is denoted $M(t_1 - 1,t_2 - 1; 1/\pi)$ in Corollary~\ref{discreteLaurent} 
 (it is called $M_{\pi}$ in \cite{IS}) is not an element of $E_2(F[t_1, t_1^{-1}, t_2, t_2^{-1}])$. 
 This involved additional work since Ionin and Semidetnov didn't know about the new and more powerful Lemma~\ref{L3} 
 and had to apply the weaker Lemma 2.6 of \cite{A}, which required to verify the stronger assumption
 $a \notin HB$; see also Remark~\ref{improvement} and Remark~\ref{improvement*} above. 
 \end{remark}
 
 Since our Corollary~\ref{discreteLaurent} is more general and does not just apply to $M(t_1 - 1,t_2 - 1; 1/\pi)$, 
 we are now in a position to prove that  $F[t_1, t_1^{-1}, t_2, t_2^{-1}]$ is not a $GE_2$-ring for many fields which
 do not have a discrete valuation, for instance $F = \overline{\Q}$, the algebraic closure of $\Q$. Here we will need
 the following well-known fact about extensions of discrete valuations; see for instance Section 4 of Chapter XII of \cite{L}. 
 
 \begin{fact}\label{extension}
 Let $F'$ be a field with a discrete valuation $\nu'$, normalized so that $\nu'(F^*) = \Z$, and
 $F \mid F'$ a finite field extension. Then there exists a normalized discrete valuation $\nu$ on $F$
 and a natural number $e$ (called the ramification index) such that $e \leq [F : F']$ and
 $\nu(\alpha) = e \nu'(\alpha)$ for all $\alpha \in F'$. In other words, $\frac{1}{e} \nu$ is a discrete
 valuation of $F$ (not normalized if $e > 1$) which extends $\nu'$.
 \end{fact}
 
 \begin{theo}\label{algebraic extensions}
 Let $F'$ be a field with a normalized discrete valuation $\nu'$, $F \mid F'$ an algebraic field
 extension, and $z \in F'$ with $\nu'(z) < 0$. Then, with the notation of Corollary~\ref{discreteLaurent},
 $$M(t_1-1,t_2-1;z) \in SL_2(F'[t_1, t_1^{-1}, t_2, t_2^{-1}]) \setminus E_2(F[t_1, t_1^{-1}, t_2, t_2^{-1}]).$$
 In particular, $F[t_1, t_1^{-1}, t_2, t_2^{-1}]$ is not a $GE_2$-ring.
 \end{theo}
 
 \proof Let's first assume that the extension $F \mid F'$ is finite. Choose a normalized discrete valuation
 $\nu$ on $F$ as in Fact~\ref{extension}. Then $\nu(z) = e\nu'(z) < 0$, and the claim follows immediately
 from Corollary~\ref{discreteLaurent}.\\
 Next we consider an arbitrary algebraic extension $F \mid F'$. Assume, by way of contradiction, that
 $M(t_1-1, t_2-2; z) \in E_2(F[t_1, t_1^{-1}, t_2, t_2^{-1}])$. Then $M(t_1-1, t_2-2; z)$ is a finite product of
 elementary matrices with entries in the Laurent polynomial ring $F[t_1, t_1^{-1}, t_2, t_2^{-1}]$. These 
 entries involve finitely many coefficients $\alpha_1, \ldots, \alpha_n \in F$.  Set 
 $L := F'(\alpha_1, \ldots, \alpha_n)$. Then $F' \subseteq L \subseteq F$ and $L \mid F'$ is finite since 
 $\alpha_i$ is algebraic over $F'$ for all $1 \leq i \leq n$. And, by construction, the elementary matrices whose
 product is $M(t_1-1, t_2-2; z)$ are elements of $E_2(L[t_1, t_1^{-1}, t_2, t_2^{-1}])$, which implies
 $M(t_1-1,t_2-1;z) \in E_2(L[t_1, t_1^{-1}, t_2, t_2^{-1}])$. Since $L \mid F$ is finite, this contradicts the 
 result which we already settled in the first part of this proof. 
 \qed
 
 \begin{example}\label{Q} \rm 
 Let $z \in \Q \setminus \Z$ be a rational number which is not an integer. Then the matrix
 $$M(t_1-1,t_2-1;z) = \left( \begin{array}{rr}
1 - (t_1-1)(t_2-1)z & (t_2-1)^2z\\ -(t_1-1)^2z & 1 + (t_1-1)(t_2-1)z \\ \end{array} \right)$$
is in $SL_2(\Q[t_1, t_1^{-1}, t_2, t_2^{-1}])$ but not in $E_2(\overline{\Q}[t_1, t_1^{-1}, t_2, t_2^{-1}])$.
This follows immediately from Theorem~\ref{algebraic extensions}: $z$ can be written in the form 
$z = \frac{m}{n}$ with $m \in \Z$, $n \in \N$ and $\gcd(m,n) = 1$. Since $z \notin \Z$, $n > 1$, and there exists a
prime number $p$ which divides $n$. Let $\nu' = \nu_p$ be the $p$-adic valuation on $F' =\Q$. Then $\nu'(z) < 0$,
$\overline{\Q} \mid \Q$ is algebraic, and we can apply Theorem~\ref{algebraic extensions}.\\
Of course, using the results of this paper, many more matrices in  
$SL_2(\Q[t_1, t_1^{-1}, t_2, t_2^{-1}]) \setminus  E_2(\overline{\Q}[t_1, t_1^{-1}, t_2, t_2^{-1}])$ can be produced.
For instance, we can use other elements $r_1, r_2 \in \Z_{(p)}[t_1, t_1^{-1}, t_2, t_2^{-1}]$ such that 
$(\overline{r_1}, \overline{r_2})$ is not a principal ideal of $\F_p[t_1, t_1^{-1}, t_2, t_2^{-1}]$. Or we can use 
different elements $z \in \Q[t_1, t_1^{-1}, t_2, t_2^{-1}]$, with $v(z) < 0$, where $v$ is the $p$-adic valuation
on $K = \Q(t_1,t_2)$.\\
On the other hand, one can show, using some elementary computations (which will be omitted here), that
$M(t_1-1,t_2-1;z) \in E_2(\Q[t_1, t_1^{-1}, t_2, t_2^{-1}])$ if $z \in \Z$.
\end{example}

We finally observe that most fields are algebraic extensions of fields with a discrete valuation.

\begin{theo}\label{fields}
Let $F$ be any field which is not an algebraic extension of a finite field. Then the Laurent
polynomial ring in two variables $F[t_1, t_1^{-1}, t_2, t_2^{-1}]$ is not a $GE_2$-ring.
\end{theo}

\proof Denote by $F_0$ the prime field of $F$. Hence either $F_0 = \F_p$ for a prime number $p$ or $F_0 = \Q$.
If $F \mid F_0$ is an algebraic extension, then, by our assumption, $F_0 \neq \F_p$, and hence $F_0 = \Q$. Since
$\Q$ admits many discrete valuations, the claim immediately follows from Theorem~\ref{algebraic extensions} in this case;
see also Example~\ref{Q}. Otherwise, $F$ is an algebraic extension of a field $F'$ which is a proper purely transcendental
extension of $F_0$. That means that there exists a transcendence basis $E \neq \emptyset$ for the extension $F \mid F_0$,
and, with $F' = F_0(E)$, $F \mid F'$ is algebraic and $F' \mid F_0$ is purely transcendental. It is easy to see that
$F'$ admits a discrete valuation: Take any element $t \in E$, set $E_1 := E \setminus \{t\}$ and $F_1 := F_0(E_1)$. Then
$F' = F_1(t)$ is a rational function field in one variable over $F_1$. It is well-known that every irreducible polynomial
$p = p(t) \in F_1[t]$ induces a $p$-adic discrete valuation on $F_1(t) = F'$ which is trivial on $F_1$. Therefore, we can apply 
Theorem~\ref{algebraic extensions} also in this case, and the claim is proved. \qed \\

As opposed to Theorem~\ref{algebraic extensions}, Theorem~\ref{fields} is not constructive. It does not provide explicit matrices
which are in $SL_2(F[t_1, t_1^{-1}, t_2, t_2^{-1}])$ but not in $E_2(F[t_1, t_1^{-1}, t_2, t_2^{-1}])$. 
(Who knows a transcendence basis for $\R \mid \Q$ or for $\C \mid \Q$?)
It also leaves open the 
question whether or which algebraic extensions $F$ of $\F_p$ give rise to Laurent polynomial rings $F[t_1, t_1^{-1}, t_2, t_2^{-1}]$
which are $GE_2$-rings. For a prime number $p$, Kai-Uwe Bux and I see certain similarities between the rings 
$\F_p[t_1, t_1^{-1}, t_2, t_2^{-1}]$ and $\Z[t,t^{-1}]$. Along with completing our work on the paper \cite{AB},
we are also going to further investigate the question whether the Laurent polynomial ring in two variables over $\F_p$
is a $GE_2$-ring.

\end{document}